\documentclass[11pt,a4paper]{article}
\usepackage[T1]{fontenc}    
\usepackage[authoryear,round,sort]{natbib}
\usepackage{geometry} 
\usepackage{setspace}
\usepackage{graphicx} 
\usepackage[export]{adjustbox}
\usepackage{hyperref}
\usepackage{amsfonts,amsthm,amssymb,mathtools}
\usepackage[ruled]{algorithm2e}
\SetAlFnt{\small}
\usepackage{glossaries}
\usepackage{cleveref}
\usepackage{tikz}
\usetikzlibrary{arrows.meta}
\usepackage{booktabs} \usepackage{pgfplots} \usepgfplotslibrary{groupplots} \pgfplotsset{compat=1.18}
\usepackage{csquotes}

\newif\ifshowga
\showgatrue

\newtheorem{theorem}{Theorem}[section]

\newtheorem{lemma}[theorem]{Lemma}
\newtheorem{remark}[theorem]{Remark}

\definecolor{rwthblue}{RGB}{0,84,159}
\definecolor{rwthlightblue}{RGB}{142,186,229}
\definecolor{rwthorange}{RGB}{246,168,0}
\definecolor{rwthgrey}{RGB}{156,158,159}

\theoremstyle{definition}
\newtheorem{definition}{Definition}[section]

\usepackage[nolist]{acronym}
\acrodef{PV}[PV]{photovoltaics}
\acrodef{ESM}[ESM]{\emph{energy system model}}
\acrodef{NOSS}[NOSS$_\alpha$]{\emph{$\alpha$-near-optimal solution space}}
\acrodef{NOSSr}[NOSS$_\alpha^{\,r}$]{\emph{restricted $\alpha$-near-optimal solution space}}
\acrodef{LP}[LP]{\emph{linear program(-ming)}}
\acrodefplural{LP}[LPs]{\emph{linear programs}}
\acrodef{DAG}[DAG]{\emph{directed acyclic graph}}
\acrodef{MILP}[MILP]{\emph{mixed-integer linear program(-ming)}}
\acrodef{TAC}[TAC]{\emph{total annual cost}}
\acrodef{MGA}[MGA]{\emph{modelling to generate alternatives}}
\acrodef{SDP}[SDP]{\emph{sequential decision problem}}
\acrodef{NOC}[$\mathcal{NOC}_\alpha$]{\emph{$\alpha$-near-optimal transformational corridor}}
\acrodef{ApxNOC}[$\mathcal{NOC}_\alpha^{apx}$]{\emph{$\alpha$-near-optimal approximate transformational corridor}}
\acrodef{RepNOC}[$\mathcal{NOC}_\alpha^{rep}$]{\emph{$\alpha$-near-optimal representative transformational corridor}}

\title{Transformational Corridors \\for Sequential Decision Problems}
\author{
  Felix Engelhardt\textsuperscript{a,}\thanks{These authors contributed equally to this work. Mail: \href{mailto:s.kebrich@fz-juelich.de}{s.kebrich@fz-juelich.de}, \href{mailto:engelhardt@combi.rwth-aachen.de}{engelhardt@combi.rwth-aachen.de}},
  Sebastian Kebrich\textsuperscript{b,}\footnotemark[1]\textsuperscript{ }
  \thanks{Corresponding author. E-mail address: \href{mailto:s.kebrich@fz-juelich.de}{s.kebrich@fz-juelich.de}}
  ,
  Christina B\"using\textsuperscript{a},
  Heidi Heinrichs\textsuperscript{b,c}\\[1.5ex]
  {\footnotesize\begin{tabular}{@{}c@{}}
  \textsuperscript{a}Chair of Combinatorial Optimization, RWTH Aachen University, Aachen, Germany\\
  \textsuperscript{b}Forschungszentrum J\"ulich GmbH, Institute of Climate and Energy Systems --\\
  J\"ulich Systems Analysis (ICE-2), J\"ulich, Germany\\
  \textsuperscript{c}Chair of Energy Systems Analysis, Faculty IV, University of Siegen, Siegen, Germany
  \end{tabular}}}
\date{}

\newcommand\abs[1]{\left|#1\right|}
\newcommand{\T}{\ensuremath{\mathcal{T}}}

\begin{document}
\ifshowga
  \setcounter{page}{0}
  \thispagestyle{empty}
  \section*{}
  \begin{center}
    \includegraphics[width=\textwidth]{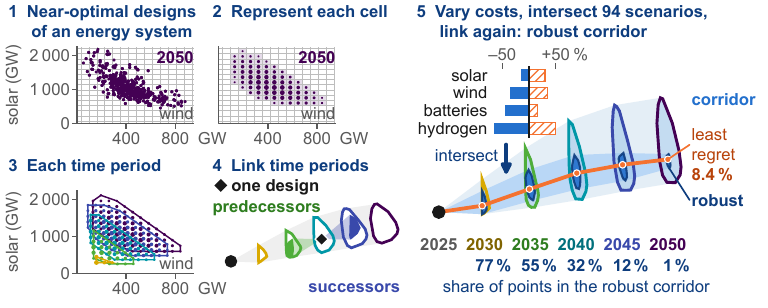}
  \end{center}
  {\small\singlespacing\noindent
  Transformational corridor of solar and wind capacity in Germany, France and Italy (GW, 10\,\% slack).
  (1)~Near-optimal designs for 2050 found by modelling to generate alternatives (MGA), on a grid.
  (2)~Representative point of every near-optimal cell; larger dots stand for more near-optimal points.
  (3)~Representative points of each time period.
  (4)~Linking the time periods gives the corridor; one design for 2040 is shown with its direct predecessors (2035)
  and successors (2045).
  (5)~The 94 cost scenarios vary the investment costs in the ranges shown (2050, in \% of the expected costs) and the
  fuel prices; intersecting their near-optimal spaces and linking again gives the robust corridor, with its share of the
  corridor points. Least regret: a pathway with the smallest worst-case relative regret, 8.38\,\%, against 9.52\,\% for
  the cost optimum. 
  \clearpage
\fi

\maketitle

\begin{abstract}
Long-term sequential decisions, such as infrastructure expansion, are usually planned myopically, which ignores lock-in effects, or with perfect foresight. Decision makers, however, need to know which of today's options enable good performance now and in the future. 
We introduce transformational corridors: the largest sets of decisions that lie on at least one near-optimal pathway, i.e.\ a pathway whose cost exceeds the optimal cost of every time period by at most a given slack. We compute corridors from samples of near-optimal solutions in time quadratic in the sample size and linear in the number of time periods, with bounded approximation error.
The smallest slack for which a corridor exists follows from a bottleneck path computation; it measures intertemporal fairness.
In a multi-period facility location problem, lock-in effects remove up to 99.9\,\% of the near-optimal solutions of a time period, yet corridors and pathways therein exist for slacks of 0.75\,\%. 
In a capacity expansion model, perfect-foresight alternatives within 5\,\% of the total optimum exceed the optimum of a time period by up to 22\,\%. There, perfect foresight would need about $30$ times as long to compute as many alternatives. Under $94$ cost scenarios, the cost-optimal pathway has a worst-case relative regret of $9.52$\,\%, whereas the corridor for a $1$\,\% slack under nominal costs already contains a pathway with the smallest achievable worst-case relative regret, i.e. $8.38$\,\%. Corridors keep options that myopic alternatives lose to lock-in and the least-regret pathway that perfect-foresight alternatives miss.
\end{abstract}
\noindent\textit{Keywords:} OR in energy; Near-optimal solutions; Modelling to generate alternatives; Capacity expansion planning; Sequential decision problems

\section{Introduction}
Strategic, tactical and operational are three levels we commonly use to characterise optimisation problems~\citep{Schmidt2000}. 
At the far end of the strategic level, long-term \acp{SDP}~\citep{Powell2019} are a kind of strategic problem that frequently appears in the context of infrastructure planning for fields such as energy systems, transportation and provision of public services~\citep{AhmadiJavid2017,Owen1998}.
Modelling these problems is challenging for several reasons. 

First, for long-term \acp{SDP} significant uncertainties may affect both operations and parametric assumptions for long-term planning, such as capital costs~\citep{Moret2020}.
For example, \citet{RuizManuel2026} criticise that long-term \acp{ESM} either rely on perfect foresight, but have a low level of detail, or, increasingly, plan myopically in high detail, with limited regard for long-term policy goals. Furthermore, they point out that truncating the planning problem to a finite horizon causes end effects: close to the end of the horizon, models favour options with low investment but high operating costs over long-lived, capital-intensive ones. 

Second, time is an explicit dimension of any solution, i.e. not only the end state of a system matters, but also the path to get there.
Several methodological contributions have focused on modelling and computing transitional pathways~\citep{Sinha2024,Baxter2014}.
For example, \citet{Prinsloo2026} argue that transition pathway design is as important as optimising an end state, since intermediate systems can deviate from favourable trade-offs and cause inefficient investment and technological lock-in. 
\citet{Haasnoot2013} propose adaptive policy pathways, which map sequences of actions and the conditions under which they stop meeting their objectives, for dealing with deep uncertainty.

Third, the decisions in long-term \acp{SDP} tend to affect different groups of stakeholders with different, and complex interests.
Thus, instead of providing a single \enquote{optimal} solution, mathematical decision support needs to be able to illustrate meaningful options, available trade-offs and practical restrictions on choices taken~\citep{Lau2024,VageroEtAl2026,DeCarolis2011,Trutnevyte2016}.

This work is about identifying and visualising which good options remain for decision makers when long-term uncertainties and dependencies over time are taken into account.
Our contribution is a methodology for designing and visualising \emph{transformational corridors}, representing many transformational pathways at the same time:
\begin{itemize}
\item We introduce period-wise near-optimality and define transformational corridors as the solutions per time period that lie on pathways that are near-optimal in every time period (\Cref{sec:exact_noss}).
\item We show that these sets of pathways are the largest sets with feasible predecessors and successors, representing all near-optimal pathways exactly, and that we can compute representative corridors from finite samples in $\mathcal{O}(S_{\max}^2\lvert \T \rvert)$ (\Cref{sec:rep_noss}).
\item We give approximation guarantees for corridors computed from $\delta$-covers, and show that a corridor exists if and only if $\alpha \ge \alpha^*$, where $\alpha^*$ also measures intertemporal fairness (\Cref{sec:rep_noss}).
\item We compare corridors to perfect-foresight and myopic planning (\Cref{sec:advantages}), illustrate them on a multi-period facility location problem (\Cref{sec:facility_location_example}), and then apply them to an energy system transformation model of Germany, France and Italy, also under cost uncertainty scenarios (\Cref{sec:case_study}).
\end{itemize}

We design pathways relative to each period's own cost optimum: Consider a multi-period facility location problem with time $t \in \T$, locations $i \in I$ and customers $j \in J$. Investing in a facility incurs costs $f_{it}$ per time period thereafter. 
Customers have time-dependent demand $d_{jt}$ and costs $c_{ijt}$ for serving them at a facility.
For simplicity, let facilities have a fixed capacity $Q_i$, and we assume that facilities cannot be decommissioned. However, customers can be reassigned between different time periods.
Then, we formulate this as a \ac{MILP}, see~\ref{example_1}. Here, $x_{it} \in \{0,1\}$ represents facility $i$ being open in time period $t$, and $y_{ijt} \ge 0$ is the share of the demand of customer $j$ served by facility $i$ in time period $t$. 

\begin{align}\tag{Example 1}\label{example_1}
\min \sum_{t\in\T}w_t\left(\sum_{i \in I} f_{it}x_{it} + \sum_{i \in I,\, j\in J} c_{ijt}y_{ijt}\right)
& \\
\text{s.t.}\sum_{i \in I} y_{ijt} = 1& \;\;\forall j \in J, t\in\T\tag{Assignment}\\
\sum_{j \in J}d_{jt}y_{ijt} \le Q_ix_{it}& \;\;\forall i\in I, t\in\T\tag{Capacity}\\
x_{i(t-1)} \le x_{it}& \;\;\forall i\in I, t\in\T,t\neq0\tag{Consistency}\\
x_{it} \in \{0,1\},\; y_{ijt} \ge 0& \notag
\end{align}

In this objective, we assign different weights $w_t$ to different time periods $t \in\T$. This is for illustration purposes only; the canonical choice is $w_t=1$ for all $t\in\T$~\citep{Nickel2019}, or some time-dependent discount factor~\citep{GarciaGusano2016}. 
In their review, \citet{Nickel2019} discuss several variations of multi-period facility location problems. They point to integrating uncertainty into those, and to multi-criteria optimisation, i.e. considering different stakeholder interests, as ongoing research challenges.

We focus on what $w_t$ represents, i.e. the weight of the costs incurred in time period $t$.
In practice, this might be the variable cost of energy carriers for energy systems, ticket prices for transportation, or insurance and tax for healthcare infrastructure. 
For example, consider a variant of \ref{example_1} in which opening a facility incurs high one-time costs that rise over time, and negligible costs during operations. In that case, a globally optimal strategy would be to open all needed facilities as early as possible, leading to high costs in the here and now.
Conversely, depending on the time horizon, it might be expedient to open facilities that serve customers well during the beginning of $\T$, but that become obsolete thereafter.
Intergenerational equity is well established in welfare economics, although there is no consensus on what is equitable~\citep{Asheim2010}. Temporal distributions have been incorporated into sustainable project selection and a small number of resource-allocation models~\citep{MathesonEtAl1997,XuEtAl2019}; these works are part of the broader literature on inequity-averse optimisation~\citep{Karsu2015}. Nevertheless, temporal fairness remains uncommon in applied and energy-system optimisation, where justice considerations have predominantly been spatial or between current stakeholder groups~\citep{VageroZeyringer2023}. Recent \ac{MGA} reviews and applications consider outcomes across countries as well as stakeholder preferences~\citep{Lau2024,PedersenEtAl2023,VageroEtAl2026}, but, to the best of our knowledge, previous work has not linked \ac{MGA} to intertemporal fairness.
In this work, we treat such planning problems as a sequence of restricted \ac{MGA} problems: in each time period, we only allow decisions that lead to near-optimal future decisions and that can themselves result from near-optimal past decisions, see~\Cref{sec:exact_noss}.
This is different from multistage combinatorial optimisation, where a sequence of instances is solved with one solution per stage/period, and changes between consecutive solutions are penalised or similarity between them is rewarded, compare e.g.~\citep{Gupta2014,Bampis2018,Chimani2022}. Instead, we model transitions as hard constraints, bound the cost of every period, and compute sets of solutions per period rather than a single sequence.
Close to our approach, \citet{Prinsloo2026} construct a graph whose vertices are sampled system configurations and whose arcs are admissible expansion steps. Then they remove configurations that do not lie on a path from the current to a pre-selected target configuration, and enumerate the remaining paths to find those whose intermediate states stay close to the Pareto front of the target space. In contrast, our time periods have their own feasible sets and costs, we do not fix an end state, and we represent all near-optimal pathways by one set per time period instead of enumerating them. Moreover, we bound the cost of every time period, whereas a hypervolume-based measure can shift slack and thus costs between time periods.
\citet{Schricker2026} explore all transition pathways whose discounted total cost stays within a regret tolerance of the perfect-foresight optimum in every price scenario, with inner and outer approximations that direct the search and bound the exploration error. Their scenario-wise bounds correspond to our period-wise bounds, with scenarios in place of time periods. However, they bound the total cost of a pathway, which similarly allows shifting costs between time periods, see~\Cref{sec:advantages}. 
Moreover, for \acp{LP} with linear reachability maps, the near-optimal transformational pathways form a polyhedron whose projection onto time period $t$ is $\acs{NOSSr}(t)$ (\Cref{def:trans_corridor}), and which could be explored in the same way. We instead only solve \acp{LP} of single time periods, and our approach also applies to non-convex feasible sets and reachability maps, see~\Cref{sec:facility_location_example}.

\citet{VanGreevenbroek2025_Hydrogen} extend near-optimal spaces to myopic planning: at each horizon, a design must cost at most $(1+\alpha)$ times the optimum of the myopic cost-optimal pathway and be reachable from a near-optimal design of the previous horizon. These sets require near-optimal predecessors but not successors, and are explored by minimising or maximising one variable along a sequence of horizons. We instead benchmark every period against its optimum, which does not depend on past decisions, and also require near-optimal successors.

Mathematically, the challenge with this decomposition approach is that the near-optimal solution space of a single time period may already be exponentially large or, for \acp{LP}, infinite. We therefore work with representative sets of solutions and give conditions under which they approximate the \ac{NOC}. We finish with a conclusion and an outlook on further research.

\section{Near-optimal Transformational Corridors}
We consider investment problems where decisions are taken over a discrete time horizon $\T = \{0, ...\,, T \}$. 
Specifically, we restrict ourselves to minimisation problems with strictly positive costs, i.e. $OPT(t)>0$ for all $t \in \T$\footnote{\label{fn:negative} The definition of \acs{NOSS} can be extended to negative objectives by
replacing $(1+\alpha)OPT(t)$ with $OPT(t) + \alpha\lvert OPT(t)\rvert$. Then, maximisation can be covered by inverting the objective.}. 
We assume any solution $x$ can be represented as a sequence of vectors $x_t \in \mathbb{Z}^m \times \mathbb{R}^n$, and the vectors $x_t$ represent the decisions of period $t$. 
We write $x = (x_0 ,  ...\,,  x_T)$ for solutions.
In \ref{example_1}, $x_t$ consists of the variables $y_{ijt}$ and $x_{it}$ of time period $t$, and the consistency constraints define $\Theta_t$.
We assume that the costs incurred in period $t$ only depend on the decisions therein, e.g. annualised costs of the installed capacity at time-period-$t$ prices plus operating costs. We denote the costs in period $t$ by $C_t\colon \mathcal{X}_t \to \mathbb{R}_{>0}$, e.g. $C_t(x_t) = c_t^{\intercal}x_t$ for a linear model.

\subsection{Exact Near-optimal Solution Spaces}\label{sec:exact_noss}
\paragraph{Period-wise near-optimality.} The period-wise \acf{NOSS} at time period $t$  consists of all feasible solutions within $(1+\alpha)$ of the cost of an optimal solution for time period $t$.

\begin{definition}[Period-wise near-optimality]\label{def:period_wise_near_opt}
    We write $\mathcal{X}$ with $\mathcal{X}_t \subseteq \mathbb{Z}^m \times \mathbb{R}^n$ for the set of feasible solutions in time period $t$. Then \ac{NOSS} is given by

\begin{align}
    \label{eq:noss} \tag{\ac{NOSS}}\ac{NOSS}(t) \coloneqq \{y \in \mathcal{X}_t : C_t(y) \le (1+\alpha)\cdot \underbrace{\min_{x \in \mathcal{X}_t}C_t(x)}_{\coloneqq OPT(t)}\}
\end{align}
where we assume $\ac{NOSS}(0)= \{x_0\}$ to be a fixed partial starting solution.
\end{definition}

Period-wise near-optimality relies on there being a meaningful interpretation of feasibility and costs during an individual time period. For our application case, capacity expansion planning for energy systems, feasibility means being operable subject to a reference year’s weather and demand data, see~\Cref{sec:case_study}. Costs are total annual costs. 
In this definition, the solutions we track do not contain operations, just the requirement that operations could be scheduled in a way that demand is always met.
This differs from the standard model of near-optimality, where a single, overall $1+\alpha$ constraint is used~\citep{Brill1982,DeCarolis2011,Lau2024,Finke2026}.

\begin{remark}\label[remark]{rem:periodwise}
    Period-wise near-optimality implies global near-optimality under arbitrarily weighted objectives. For any period-wise near-optimal solution $x \coloneqq (x_0, ...\,,x_T)$,
    \begin{align*}
        \sum_{t \in \T} w_t C_t(x_t) \le (1+\alpha)\sum_{t \in \T} w_t\, OPT(t) \le (1+\alpha)\, OPT_w
    \end{align*}
    for arbitrary non-negative weights $w$, where $OPT_w$ denotes the cost of a cheapest solution, i.e. of a cheapest transformational pathway once reachability maps are introduced below. Here, the final step follows from the fact that the overall objective can be no better than the weighted sum of the optimal partial objectives.  
\end{remark}

\paragraph{Lock-in effects and transformational corridors.} 
So far, we only introduced restrictions to feasibility for individual time periods. 
However, restrictions derive from decisions previously taken.
We denote the restrictions between subsequent time periods via a set of reachability maps $\Theta$ with $\Theta_t: \mathcal{X}_t \times \mathcal{X}_{t+1} \to \{0,1\}$, where $\Theta_t(x_t,x_{t+1}) = 1$ implies that $x_{t+1}$ is a viable successor of $x_t$.
Now we are interested in those elements of the space of feasible solutions $\mathcal{X}$ that constitute \emph{transformational pathways}, i.e. complete sequences of partial solutions  that satisfy some set of restrictions described through $\Theta$:

\begin{definition}[Transformational Pathway]
Given a set of feasible solutions $\mathcal{X}$ and a reachability map $\Theta$, we call a solution $x \in \mathcal{X}$ a \emph{transformational pathway} if and only if $\Theta_t
(x_t,x_{t+1}) = 1$ for all $t \in \T\setminus\{T\}$.
\end{definition}

As in \ac{MGA}, we restrict these pathways by a cost bound:

\begin{definition}[Transformational Corridor]\label{def:trans_corridor}
A \ac{NOC} is the sequence of \acp{NOSSr} $(\acs{NOSSr}(0), ...\,, \acs{NOSSr}(T))$ of all partial solutions that belong to transformational pathways whose costs are within $(1+\alpha)$ of every period-wise optimum for every time period, i.e.
$$ \ac{NOSSr}(t) \coloneqq \{x_t : x \text{ is a transformational pathway},\, \underbrace{x_\tau \in \ac{NOSS}(\tau)~\forall \tau \in \T}_{\text{near-optimality}}\}.$$
This is equivalent to $\ac{NOSSr}(t)$ being the projection of the set of all near-optimal transformational pathways on the variables belonging to time period $t$. 
\end{definition}

Assuming that the costs incurred during a time period $t$ are primarily paid by users---through electricity bills, fares, taxes, or charges used to refinance public infrastructure---period-wise near-optimality ensures no generation of users pays a disproportionate amount to account for the cost of system transformation.

\paragraph{A computationally suitable formulation.}
In general, the number of transformational pathways grows exponentially with $\lvert\T\rvert$, so that explicitly enumerating all near-optimal transformational pathways is out of the question.
Still, other works construct near-optimal spaces this way, e.g.~\citet{Sinha2024} assume perfect foresight and then compute $1\,100$ \ac{MGA} pathways with a single $1\,\%$ slack on total system cost, which they summarise by percentiles and $k$-means clustering. 
We present an alternative characterisation of \ac{NOC} in~\Cref{lem:trans_corridor}, where, instead of the global \enquote{being part of a path}-property, we demand that during each time period, excluding the first and the last, elements in \ac{NOC} have both feasible predecessors and successors.

\begin{lemma}\label[lemma]{lem:trans_corridor}
The family $(\ac{NOSSr}(t))_{t \in \T}$ is the largest family $(S_t)_{t \in \T}$ with $S_t \subseteq \ac{NOSS}(t)$ such that every $x \in S_t$ has a predecessor $x' \in S_{t-1}$ with $\Theta_{t-1}(x',x)=1$ if $t \ge 1$, and a successor $x'' \in S_{t+1}$ with $\Theta_t(x,x'')=1$ if $t \le T-1$.
\end{lemma}

\begin{proof}
    The sets $\ac{NOSSr}(t)$ satisfy both conditions, since any $x_t$ belongs to at least one period-wise near-optimal pathway $x$ that induces predecessors and successors.
    Conversely, let $(S_t)_{t \in \T}$ be any family that satisfies both conditions.
    Pick an arbitrary $x_t \in S_t$. It must hold that $x_t$ is either the starting solution, i.e. $x_t=x_0$, or it must have a predecessor in $S_{t-1}$. Repeatedly applying this argument gives us a sequence $x_0, ...,\,x_t$.
    Analogously, the successor condition yields $x_{t+1}, ...\,, x_T$. Then, $(x_0, ...\,, x_T)$ is a near-optimal transformational pathway, and thus $S_t \subseteq \ac{NOSSr}(t)$.
\end{proof}

In terms of viability theory, $\ac{NOSSr}(t)$ is the intersection of the set reachable from $x_0$ within \ac{NOSS} and the finite-horizon viability kernel of the sets $\ac{NOSS}(\cdot)$ under the set-valued dynamics given by $\Theta$~\citep{Aubin2011}.

\subsection{Representative Transformational Corridors}\label{sec:rep_noss}
Even exactly computing \ac{NOC} is impractical for most applications. More so, an explicit representation of \ac{NOC} may still be exponential in size, e.g. for \ac{MILP} models.
Instead, we consider \emph{representative transformational corridors}:

\begin{definition}[Representative Transformational Corridor]\label{def:rep_transformation}
    An \ac{RepNOC} is a sequence of finite subsets $S_0, ...\,, S_T$ of near-optimal restricted solution spaces, i.e.
$ \ac{RepNOC} \coloneqq (S_0, ...\,, S_T) \subseteq \ac{NOC}$
    where given $t \in \{0, ...\,,T\}$ and reachability maps $\Theta_t$ for all $t\neq T$
    \begin{enumerate}
        \item any $x \in S_t$ is near-optimal, i.e. $x \in \ac{NOSS}(t)$,   
        \item any $x \in S_t$ has a predecessor $ x' \in S_{t-1}$ for $t \ge 1$ ($\Theta_{t-1}(x',x)=1$),
        \item any $x \in S_t$ has a successor $x'' \in S_{t+1}$ for $t < T$ ($\Theta_t(x,x'')=1$).
    \end{enumerate}
\end{definition}

Thus, a \ac{RepNOC} consists of finitely many near-optimal solutions per time period that all lie on transformational pathways. To compute it, we use the following digraph.

\begin{definition}[Corridor digraph]\label{def:digraph}
For finite sets $S_0, \dots, S_T$ with $S_0 = \{x_0\}$, let $D(S_0, \dots, S_T) = (V,A)$ with $V \coloneqq \bigcup_{t \in \T} \{t\} \times S_t$ and $A \coloneqq \bigcup_{t \in \T \setminus \{T\}}\{((t,x),(t+1,x')) : x \in S_t,~x' \in S_{t+1},~\Theta_t(x,x')=1\}$.
\end{definition}

\begin{figure}
    \centering
    \begin{tikzpicture}[
  x=2.2cm, y=1.1cm,
  kept/.style={circle, draw=rwthblue, fill=rwthlightblue, thick, minimum size=6mm, inner sep=0pt},
  removed/.style={circle, draw=rwthgrey, fill=white, dashed, thick, minimum size=6mm, inner sep=0pt},
  arc/.style={-{Stealth[length=2mm]}, rwthblue, thick},
  removedarc/.style={-{Stealth[length=2mm]}, rwthgrey, dashed},
  path/.style={-{Stealth[length=2.4mm]}, rwthorange, line width=1.6pt}
]
  \node[kept] (a)  at (0, 0) {\footnotesize $x_0$};
  \node[kept] (b1) at (1, 1) {};
  \node[kept] (b2) at (1, 0) {};
  \node[removed] (b3) at (1,-1) {};
  \node[kept] (c1) at (2, 1) {};
  \node[removed] (c2) at (2, 0) {};
  \node[removed] (c3) at (2,-1) {};
  \node[kept] (d1) at (3, 0.5) {};
  \node[removed] (d2) at (3,-0.5) {};
  \draw[arc] (a) -- (b1);
  \draw[arc] (b1) -- (c1);
  \draw[removedarc] (b2) -- (c2);
  \draw[removedarc] (b3) -- (c3);
  \draw[removedarc] (c3) -- (d2);
  \draw[path] (a) -- (b2);
  \draw[path] (b2) -- (c1);
  \draw[path] (c1) -- (d1);
  \foreach \t in {0,1,2,3} \node at (\t,-1.6) {\small $t=\t$};
  \begin{scope}[shift={(4.0,0.9)}]
    \node[kept, minimum size=4mm] at (0,0) {};
    \node[right] at (0.12,0) {\small in $\mathcal{NOC}^{rep}_\alpha$};
    \node[removed, minimum size=4mm] at (0,-0.6) {};
    \node[right] at (0.12,-0.6) {\small removed};
    \draw[path] (-0.12,-1.2) -- (0.1,-1.2);
    \node[right] at (0.12,-1.2) {\small pathway};
  \end{scope}
\end{tikzpicture}
    \caption{Digraph $D$ for finite sets $S_0, ...\,, S_3$. Dashed solutions and arcs are removed by~\Cref{alg:compute_nossr}: the lowest solution in $t=1$ has no predecessor, the middle one in $t=2$ has no successor, and the remaining dashed solutions lose all predecessors in the process. The remaining solutions form \ac{RepNOC}; one transformational pathway is highlighted.}
    \label{fig:example_graph}
\end{figure}
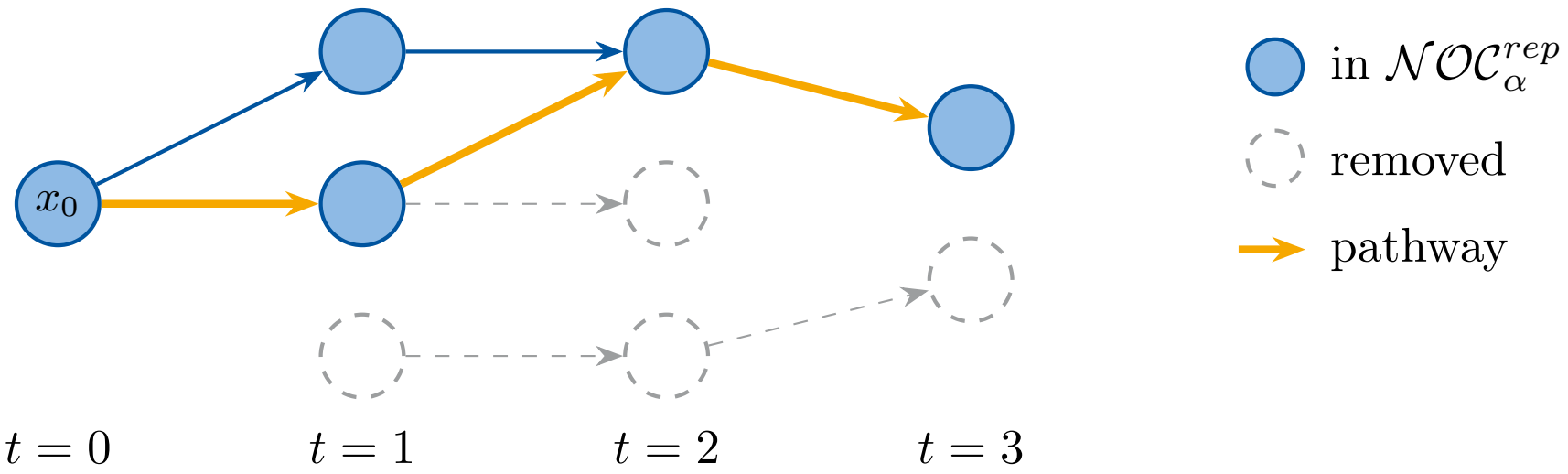

Since every arc leads from layer $t$ to layer $t+1$, $D$ is a layered \ac{DAG}.
\Cref{fig:example_graph} illustrates the digraph, and its construction.

In the terminology of decision diagrams, $D(\ac{RepNOC})$ is a layered diagram with one layer per time period, in which every path from $x_0$ to the last layer is a representative transformational pathway. Hence, techniques for optimisation over decision diagrams, such as shortest paths with additional resource constraints, apply directly~\citep{Bergman2016}.
Further, we can use the fact that the graph representation above is acyclic to compute a $\ac{RepNOC}$ from partial near-optimal solution sets $S_t \subseteq \ac{NOSS}(t)$.

\begin{theorem}[Computing \ac{NOSSr}]
    \label{thm:reachability}
    Assume you are given finite\footnote{For discrete and bounded problems, this is trivial. However, for \acp{LP}, the \ac{NOSS} is continuous and thus not finite. When using \ac{RepNOC}, we can bypass this issue by discretising the continuous spaces.} sets $S_t \subseteq \ac{NOSS}(t)$ with $S_0=\{x_0\}$ and reachability maps $\Theta_t$ for $t \in \T$. Then,~\Cref{alg:compute_nossr} computes the largest $\alpha$-near-optimal representative transformational corridor  $\ac{RepNOC} \subseteq (S_0, ...\,, S_T)$ in $\mathcal{O}(S_{\max}^2\cdot{\lvert \T \rvert})$ evaluations of $\Theta$, where $S_{\max}= \max_{t\in \T}\{\lvert S_t\rvert\}$.
\end{theorem}

\begin{algorithm}[t]
\SetAlgoNoEnd\
\caption{Compute \ac{NOSSr}}
\label{alg:compute_nossr}
\KwData{Time horizon $\T$, period-wise sets $S_t$, reachability maps $\Theta_t$}
\KwResult{Largest temporally consistent corridor \ac{RepNOC}}
Define counters $c_{pre},c_{suc}: \bigcup_{t \in \T} \{t\} \times S_{t} \to \mathbb{N}_{\ge 0}$\;
Set $c_{pre}(s)=1$ for $s \in S_0$ and $0$ otherwise \\
Set $c_{suc}(s)=1$ for $s \in S_T$ and $0$ otherwise\\

\# Phase 1: Count successors and predecessors

\For{$t \in \T, 1 \le t \le T$}{
    \For{$x \in S_{t-1}$}{
        \For{$x' \in S_{t}$}{
            Increment $c_{suc}(x)$ by $\Theta_{t-1}(x,x')$ \\
            Increment $c_{pre}(x')$ by $\Theta_{t-1}(x,x')$ 
        }  
    }
}

\# Phase 2: Remove unreachable solutions\\
Set $R = \emptyset$\\
\For{$t \in \T, x \in S_{t}, 0 \le t \le T$}{
    \If{$c_{pre}(x) = 0$ or $c_{suc}(x) = 0$}{
    Add $(x,t)$ to $R$
    }
}

\While{$R\neq \emptyset $}{
    Remove an arbitrary $(x,t)$ from $R$\\
    \If{$t \ge 1$}{
    \For{$x' \in S_{t-1}$}{
        Decrement $c_{suc}(x')$ by $\Theta_{t-1}(x',x)$\\
        \If{$c_{suc}(x') = 0$}{
            Add $(x',t-1)$ to $R$
        }
    }}

    \If{$t < T$}{ 
    \For{$x' \in S_{t+1}$}{
        Decrement $c_{pre}(x')$ by $\Theta_{t}(x,x')$ \\
        \If{$c_{pre}(x') = 0$}{
            Add $(x',t+1)$ to $R$
        }
    } }

    Remove $x$ from $S_{t}$
}
Return $\ac{RepNOC} = (S_0,\,... ,\,S_T)$
\end{algorithm}

\begin{proof}
The componentwise union of two representative transformational corridors in $(S_0, \dots, S_T)$ is again one, since the predecessor and successor conditions are preserved under unions. Hence, a unique largest one $\ac{RepNOC}^* = (S^*_0, \dots, S^*_T)$ exists.
Phase~1 evaluates $\Theta_{t-1}(x,x')$ once for every pair $x \in S_{t-1}$, $x' \in S_{t}$, i.e.\ at most $S_{\max}^2(\lvert \T \rvert-1)$ times. In phase~2, every element is removed at most once, and each removal evaluates $\Theta$ for at most $2S_{\max}$ elements, i.e.\ at most $2S_{\max}^2\lvert \T \rvert$ times.
Throughout phase~2, $c_{pre}$ and $c_{suc}$ count the predecessors and successors among the remaining elements. As long as no element of $\ac{RepNOC}^*$ has been removed, each of them has $c_{pre} \ge 1$ and $c_{suc} \ge 1$, so none of them is ever added to $R$ or removed. At termination, $R = \emptyset$, so every remaining element has $c_{pre} > 0$ and $c_{suc} > 0$, and $(S_0, \dots, S_T)$ satisfies~\Cref{def:rep_transformation}. By maximality, $S_t = S^*_t$ for all $t \in \T$.
\end{proof}
\Cref{alg:compute_nossr} is a known technique in disguise: if we view the time periods as variables with domains $\ac{NOSS}(t)$ and the reachability maps $\Theta_t$ as binary constraints, the sets $\ac{NOSSr}(t)$ are the largest arc-consistent domains~\citep{Mackworth1977}, and~\Cref{alg:compute_nossr} corresponds to the support counting as proposed by Mohr and Henderson, see specifically algorithm AC-4~\citep{Mohr1986}. Since this constraint network is a chain, arc consistency suffices for every remaining value to extend to a complete solution~\citep{Freuder1982}, which is why the period-wise sets represent all near-optimal pathways exactly.

Since $D$ is a \ac{DAG}, a cheapest pathway in $D(\ac{RepNOC})$ is found in $\mathcal{O}(|V| + |A|)$, without solving further optimisation problems.
As $\ac{NOSS}(t)$ grows with $\alpha$, so do the sets $\ac{NOSSr}(t)$, i.e. corridors for different $\alpha$ are nested. Hence, a representative corridor for $\alpha' < \alpha$ can be computed from the samples for $\alpha$ by applying~\Cref{alg:compute_nossr} to $S_t \cap \mathrm{NOSS}_{\alpha'}(t)$. Similarly, applying~\Cref{alg:compute_nossr} to $S_t \cap \mathrm{NOSS}'_{\alpha}(t)$, where $\mathrm{NOSS}'_{\alpha}(t)$ is defined with alternative costs $C'_t$ in period $t$, yields the pathways that are near-optimal for both $C_t$ and $C'_t$.
Further, we can check properties that affect the whole planning horizon.
For example, say you are only interested in solutions that satisfy a certain CO$_2$-budget over the planning period. 
Restricting \ac{RepNOC} to that can be modelled as a reachability problem.
We use the average CO$_2$ emissions of two subsequent solutions to define a CO$_2$ usage for arcs in $D(\ac{RepNOC})$. Then we keep a solution if its cheapest CO$_2$ path from $x_0$ plus its cheapest CO$_2$ path to time period $T$ stays within the given budget, which can be done in the aforementioned $\mathcal{O}(|V| + |A|)$.
This removes all solutions on no budget-feasible pathway, but remaining solutions may still lie on infeasible pathways; finding a cheapest budget-feasible pathway is a constrained shortest path problem~\citep{Handler1980}.
Thus, after computing \ac{RepNOC}, we can then restrict it to further criteria that cannot be modelled for individual time periods, i.e. as part of $\mathcal{X}_t$.\\

\paragraph{Approximation quality.}
Under two assumptions, the \ac{ApxNOC} approximates the \ac{NOC} arbitrarily well. First, the sets $S_t \subseteq \ac{NOSS}(t)$ need to form a $\delta$-cover, i.e. every $x \in \ac{NOSS}(t)$ needs to have some $s \in S_t$ with $\lVert x - s \rVert_\infty \le \delta$. A finite $\delta$-cover exists whenever $\ac{NOSS}(t)$ is bounded.
Second, we require that reachability maps change gradually: $\Theta_t(x,x') = 1$ if and only if $g_t(x,x') \le 0$ for a function $g_t$ with $$ \lvert g_t(x,x') - g_t(y,y') \rvert \le L \left(\lVert x - y \rVert_\infty + \lVert x' - y' \rVert_\infty\right). $$
For example, capacity that must not be decommissioned, $x' \ge x$, gives $g_t(x,x') = \max_k (x_k - x'_k)$ and $L = 1$. Since points of a $\delta$-cover may violate $\Theta_t$ slightly, we relax it to $\Theta_t^{\varepsilon}(x,x') = 1$ if and only if $g_t(x,x') \le \varepsilon$. For (3), we further assume that each period's costs are Lipschitz continuous, i.e.~$\lvert C_t(x) - C_t(s) \rvert \le \ell_t \lVert x - s \rVert_\infty$ for all $x, s \in \ac{NOSS}(t)$; for linear costs, we have that $\ell_t = \lVert c_t \rVert_1$.

\begin{theorem}[Approximation Quality]\label{thm:apx_quality}
Let $S_t \subseteq \ac{NOSS}(t)$ be finite $\delta$-covers with $S_0 = \{x_0\}$, let $\varepsilon \ge 2L\delta$, and let $\ac{ApxNOC} = (\hat S_0, ...\,, \hat S_T)$ be the output of~\Cref{alg:compute_nossr} for $S_t$ and $\Theta_t^{\varepsilon}$. Then
\begin{enumerate}
\item every $x \in \ac{NOSSr}(t)$ has some $s \in \hat S_t$ with $\lVert x - s \rVert_\infty \le \delta$, for all $t \in \T$,
\item $\hat S_t$ is contained in $\ac{NOSSr}(t)$ computed with $\Theta^{\varepsilon}$ instead of $\Theta$, for all $t \in \T$,
\item for weights $w \ge 0$ on the costs per period, a cheapest path in $D(\ac{ApxNOC})$ costs at most $OPT_w^{\alpha} + \delta \sum_{t \in \T} w_t \ell_t$, where $OPT_w^{\alpha}$ denotes the cost of a cheapest near-optimal transformational pathway under $\Theta$.
\end{enumerate}
\end{theorem}

\begin{proof}
By~\Cref{thm:reachability}, \ac{ApxNOC} is the largest representative transformational corridor in $(S_0, ...\,, S_T)$ under $\Theta^{\varepsilon}$. We now first prove (2) and (1), then (3).

(2): By the predecessor and successor conditions, every $s \in \hat S_t$ lies on a path from $x_0$ to a solution in time period $T$ that is part of $D(\ac{ApxNOC})$. Since $\hat S_\tau \subseteq \ac{NOSS}(\tau)$ and all arcs satisfy $\Theta^{\varepsilon}$, this path is a near-optimal transformational
pathway under $\Theta^{\varepsilon}$.

(1): Let $x_t \in \ac{NOSSr}(t)$ and let $(x_0, ...\,, x_T)$ be a near-optimal transformational pathway through it. For each $\tau \in \T$, choose $s_\tau \in S_\tau$ with $\lVert x_\tau - s_\tau \rVert_\infty \le \delta$, where $s_0 = x_0$. Since $g_\tau(x_\tau, x_{\tau+1}) \le 0$, we have for all $\tau < T$ $$ g_\tau(s_\tau, s_{\tau+1}) \le g_\tau(x_\tau, x_{\tau+1}) + L\left(\lVert s_\tau - x_\tau \rVert_\infty + \lVert s_{\tau+1} - x_{\tau+1} \rVert_\infty\right) \le 2L\delta \le \varepsilon. $$
Thus, $(\{s_0\}, ...\,, \{s_T\})$ is a representative transformational corridor in $(S_0, ...\,, S_T)$ under $\Theta^{\varepsilon}$, and by maximality $s_t \in \hat S_t$.

(3): We then apply the construction from (1) to a pathway $x^*$ with cost $OPT_w^{\alpha}$. If no pathway attains $OPT_w^{\alpha}$, use one with cost at most $OPT_w^{\alpha} + \eta$ and let $\eta \to 0$. The resulting path $(s_0, ...\,, s_T)$ lies in $D(\ac{ApxNOC})$, and
$$ \sum_{t \in \T} w_t C_t(s_t) \le \sum_{t \in \T} w_t \left(C_t(x^*_t) + \ell_t \delta\right) = OPT_w^{\alpha} + \delta \sum_{t \in \T} w_t \ell_t. $$
\end{proof}

For $\varepsilon = 2L\delta$, the cost of a cheapest path in $D(\ac{ApxNOC})$ converges to $OPT_w^{\alpha}$ as $\delta \to 0$, since by (2) it is at least the cost $OPT_w^{\alpha,\varepsilon}$ of a cheapest near-optimal transformational pathway under $\Theta^{\varepsilon}$, and $OPT_w^{\alpha,\varepsilon} \to OPT_w^{\alpha}$ for $\varepsilon \to 0$ if the sets $\ac{NOSS}(t)$ are compact and a near-optimal transformational pathway exists.
While the bound in~\Cref{thm:apx_quality} is linear in $\delta$, decreasing $\delta$ may significantly increase memory requirements. 
Let $F$ be a set of features with feature map $\varphi_t\colon \mathcal{X}_t \to \mathbb{R}^{\lvert F \rvert}$, and let $r$ be our resolution, i.e.~the number of grid points per feature. Then, for a time horizon of $T$, we have at most $T\cdot r^{2\abs{F}}$ arcs.
If $S_t$ is a grid on features,~\Cref{thm:apx_quality} applies to the projected problem with costs $\min\{C_t(x) : x \in \mathcal{X}_t,~\varphi_t(x) = z\}$, provided these are Lipschitz continuous (for \acp{LP}, they are polyhedral convex) and $\Theta_t$ depends on $x_t$ only through $\varphi_t(x_t)$.

Finally, we characterise for which $\alpha$ a transformational corridor exists. For a transformational pathway $x$, let $\rho(x) \coloneqq \max_{t \in \T} C_t(x_t) / OPT(t)$, and let $\alpha^* \coloneqq \inf_x \rho(x) - 1$, where the infimum is taken over all transformational pathways.

\begin{lemma}\label[lemma]{lem:alpha_star}
If the infimum in $\alpha^*$ is attained, then $\ac{NOSSr}(t) \neq \emptyset$ for all $t \in \T$ if and only if $\alpha \ge \alpha^*$. For $\alpha = 0$, a transformational corridor exists if and only if some transformational pathway attains $OPT(t)$ in every time period $t \in \T$.
\end{lemma}

\begin{proof}
A transformational pathway $x$ satisfies $x_t \in \ac{NOSS}(t)$ for all $t \in \T$ if and only if $\rho(x) \le 1+\alpha$. For $\alpha \ge \alpha^*$, a pathway attaining the infimum satisfies this. For $\alpha < \alpha^*$, every pathway has $\rho(x) \ge 1+\alpha^* > 1+\alpha$. By~\Cref{def:trans_corridor}, the sets $\ac{NOSSr}(t)$ are non-empty if and only if
such a pathway exists.
\end{proof}

By~\Cref{rem:periodwise}, for $\alpha = \alpha^*$ every pathway in \ac{NOC} costs at most $(1+\alpha^*)\, OPT_w$. Hence, the price of intertemporal fairness $ PoF_w \coloneqq \frac{OPT_w^{\alpha^*}}{OPT_w} \quad \text{satisfies} \quad 1 \le PoF_w \le 1+\alpha^*, $ i.e. the cheapest pathway with the most balanced costs across all periods $t$ is at most a factor $1+\alpha^*$ more expensive than a globally optimal solution, cf.~\citep{Bertsimas2011}.
For finite sets $S_t \subseteq \mathcal{X}_t$, we can compute $\alpha^*$ on the digraph $D(S_0, ...\,, S_T)$ of~\Cref{def:digraph} by a bottleneck path recursion in the order of $t$.
With $\rho(t,x) \coloneqq C_t(x) / OPT(t)$, let $b(0,x_0) = \rho(0,x_0)$ and
$$ b(v) = \max\Big\{\rho(v),\, \min_{(u,v) \in A} b(u)\Big\} \quad \text{for all } v \in V \setminus \{(0,x_0)\}. $$
Then $\min_{x \in S_T} b(T,x) - 1$ is an upper bound on $\alpha^*$, computed in $\mathcal{O}(|V|+ |A|)$. It equals $\alpha^*$ if every $S_t$ contains all $x \in \mathcal{X}_t$ with $C_t(x) \le (1+\bar\alpha)\,OPT(t)$ for some $\bar\alpha \ge \alpha^*$ and the infimum in $\alpha^*$ is attained.
If we view the costs per period $t$ as $\lvert \T \rvert$ objectives, $$\rho(x) - 1 = \max_{t \in \T} \left(C_t(x_t) - OPT(t)\right) / OPT(t)$$ is the weighted Tchebycheff distance of $(C_t(x_t))_{t \in \T}$ to the ideal point $(OPT(t))_{t \in \T}$~\citep{Bowman1976,Steuer1983}. Equivalently, $\rho(x) - 1$ is the worst-case relative regret of $x$ over the time periods, and $\alpha^*$ is its minimum, i.e. the minimax-regret criterion~\citep{Aissi2009} as used by~\citet{Schricker2026}, with time periods in place of scenarios.
Thus, a pathway attaining $\alpha^*$ is weakly Pareto-optimal~\citep{Bowman1976}, and \ac{NOC} contains exactly the pathways whose  costs lie in the box $\prod_{t \in\T} [OPT(t), (1+\alpha)\,OPT(t)]$.

\subsection{Comparison to Perfect-Foresight \& Myopic Planning}\label{sec:advantages}
Long-term planning models are typically solved either with perfect foresight, i.e. as a single optimisation problem over time, or myopically, i.e. one time period after the other~\citep{Keppo2010,RuizManuel2026}. We compare both to~\ac{NOC}.
We call a transformational pathway $x^{pf}$ that minimises $\sum_{t \in \T} w_t C_t(x_t)$ a perfect-foresight pathway, and a pathway $x^{my}$ a myopic pathway if every $x^{my}_t$ minimises $C_t(x)$ over all $x \in \mathcal{X}_t$ with $\Theta_{t-1}(x^{my}_{t-1},x) = 1$.
In their deterministic form, both commit to a single pathway for one realisation of future parameters. In contrast, \ac{NOC} keeps all pathways that remain near-optimal, and robustness can be required per time period via $\mathcal{X}_t$ or against cost scenarios, as in our case study, and between time periods via $\Theta_t$.

\paragraph{No shifting of costs between time periods.} A perfect-foresight pathway may accept high costs in some time periods to reduce the total cost, see \ref{example_1}. It belongs to \ac{NOC} if and only if $\alpha \ge \rho(x^{pf}) - 1$, so $\rho(x^{pf})$ measures how unevenly it distributes costs over time. Excluding such pathways comes at a bounded price, since $PoF_w \le 1+\alpha^*$.
 \ac{MGA} for pathways usually bounds the total cost, i.e. considers all pathways with $\sum_{t \in \T} w_t C_t(x_t) \le (1+\alpha)\,OPT_w$~\citep{Sinha2024,Schricker2026}. By~\Cref{rem:periodwise}, this also contains pathways with costs concentrated in few time periods.

\paragraph{Independence of weights.} 
A perfect-foresight pathway depends on the weights $w$, e.g. on the choice of a discount rate~\citep{GarciaGusano2016}. In contrast, \ac{NOC} is defined without weights, and by~\Cref{rem:periodwise}, every pathway in \ac{NOC} costs at most $(1+\alpha)\,OPT_w$ for arbitrary non-negative weights $w$ simultaneously.

\paragraph{No dead ends.} A myopic pathway is optimal in every time period given its past, but it ignores lock-in: an early decision may make later time periods expensive or even infeasible, e.g. a
facility in \ref{example_1} that serves customers well early on but becomes obsolete later. \ac{MGA} around a myopic pathway inherits this lock-in: in every time period, it only considers successors of $x^{my}_{t-1}$, i.e.\ all $x \in \mathcal{X}_t$ with $\Theta_{t-1}(x^{my}_{t-1}, x) = 1$ and $C_t(x) \le (1+\alpha)\, C_t(x^{my}_t)$. In contrast, every $x_t \in \ac{NOSSr}(t)$ can be completed to a near-optimal transformational pathway by~\Cref{def:trans_corridor}.

\paragraph{Evaluation of additional constraints.} Once \ac{RepNOC} is computed, decisions can be evaluated without solving further optimisation problems. Fixing a decision $x_t$ and applying~\Cref{alg:compute_nossr} with $S_t = \{x_t\}$ yields the corridor that remains after this decision, and
comparing it to \ac{RepNOC} shows which options the decision forecloses, cf. the conditional range of \citet{Schricker2026}. Pathway constraints such as a CO$_2$ budget can be imposed on $D(\ac{RepNOC})$ in the same way, see~\Cref{sec:rep_noss}.
For every time period, the corridor also shows which investments are part of all near-optimal solutions, which are part of none, and where real choices remain~\citep{Voll2015}.

\section{An Application to Facility Location}\label{sec:facility_location_example}
We showcase the proposed approach on a facility location \ac{SDP}.

\subsection{Mathematical Model}
For the sake of simplicity, we assume that the only time-dependent change in our model is in the costs of open facilities, and that there is no additional cost for changing facility status between time periods. We then define:

\begin{definition}[{Sequential Facility Location}]
Let $I$ be a set of facilities, and $J$ a set of customers. 
Consider a time horizon \T.
Each facility $i \in I$ has a capacity $Q_i$, and each customer $j \in J$ has a demand $d_{j}$.
Let us assume that if facility $i$ is open in period $t$, it incurs costs $f_{it}$, and that if facility $i$ serves customer $j$, it incurs costs of $c_{ij}$.
A feasible solution consists of opening decisions for each time period $t$, together with an assignment of customers to facilities.
For each time period, each customer's demand needs to be served, and facilities can only serve customer demands up to their capacity.\footnote{This defines the set of feasible solutions $\mathcal{X}_t$ for each time period $t$. The next part specifies $\Theta_t$, i.e. the temporal linkage.}  
Finally, the number of facilities whose opening status changes between consecutive time periods is restricted to a budget of at most $\Gamma$.    
\end{definition}

This is a variant of \ref{example_1} with time-independent assignment costs $c_{ij}$ and demands $d_j$, in which, with $u_{it} \in \{0,1\}$ indicating that facility $i$ opens or closes in time period $t$, the consistency constraints are replaced by
\begin{align}
x_{it} - x_{i(t-1)} \le u_{it},~ x_{i(t-1)} - x_{it} \le u_{it}& \quad \forall i \in I,~
t \in \T\setminus\{0\},\tag{Consistency}\\
\sum_{i \in I} u_{it} \le \Gamma& \quad \forall t \in \T\setminus\{0\}.\tag{Budget}
\end{align}

\subsection{Data, Instance Generation and Computations}
To generate our instances, we used $9$  facility location instance sets of \citet{Beasley1988} from the OR-Library~\citep{Beasley1990}, which we adapt to our setting. 
Specifically, we considered instance sets IV and VI--XIII, each of which consists of four instances with warehouse costs of $7.5, 12.5, 17.5$ and $25.0$ thousand each.
We pair the $7.5$ and $12.5$, and the $17.5$ and $25.0$ instances and assume that in the first time period $t=0$, costs take the former value, and for the final time period $t=3$ the latter. We interpolate this geometrically.
For the initial solution $x_0$, we take an optimal solution for the first time period $t = 0$. 
We consider $\Gamma \in \{1, 2, 3, \lvert I \rvert\}$.
Since $\Theta_t$ only depends on the opening variables, we represent a solution by its opening vector $x_t$, whose cost includes a cheapest assignment, i.e. the optimal value of a transportation \ac{LP}.
For $\lvert I \rvert = 16$, we enumerate all $2^{16}$ opening vectors, which yields $OPT(t)$, \ac{NOSS}(t) and \ac{NOC} exactly, and compute $x^{pf}$ and $\alpha^*$ as a shortest and a bottleneck path, respectively, in the digraph of~\Cref{def:digraph} with $S_t = \mathcal{X}_t$, and $OPT_w^{\alpha^*}$ as a shortest path with $S_t = \ac{NOSS}(t)$ for $\alpha = \alpha^*$.
For $\lvert I \rvert \in \{25, 50\}$, we obtain $OPT(t)$ from the \ac{MILP} restricted to time period $t$, $x^{pf}$ from the \ac{MILP} with $x_{i0}$ fixed to $x_0$, $\alpha^* = \rho^* - 1$ from the \ac{MILP} that minimises $\rho$ subject to costs of at most $\rho\, OPT(t)$ for all $t \in \T \setminus \{0\}$, and $OPT_w^{\alpha^*}$ from the \ac{MILP} with these constraints for $\rho = 1 + \alpha^*$.
In both cases, the myopic pathway $x^{my}$ starts at $x_0$, and $x^{my}_t$ minimises the  cost over all $x \in \mathcal{X}_t$ with $\Theta_{t-1}(x^{my}_{t-1},x) = 1$, cf.~\Cref{sec:advantages}.
We consider $\alpha \in \{0, 0.5, 1, 2, 5\}\%$, and $w_t = 1$.

\subsection{Results}
\begin{figure}
\centering
\begin{tikzpicture}
\begin{groupplot}[group style={group size=6 by 1, horizontal sep=0.25cm, y descriptions at=edge left},
    scale only axis, width=1.95cm, height=2.4cm, ymode=log, ymin=1, ymax=396600, xmin=-0.3, xmax=5.3, xtick={0,1,2,5},
    xlabel={$\alpha$ [\%]}, ylabel={$\sum_t \lvert \acs{NOSSr}(t) \rvert$}, every axis plot/.append style={mark size=1.2pt},
    legend style={at={(1,-0.42)}, anchor=north east, legend columns=4, font=\scriptsize, draw=none,
        /tikz/every even column/.append style={column sep=0.3cm}},
    title style={font=\scriptsize, align=center}, tick label style={font=\scriptsize}, label style={font=\scriptsize}]
\nextgroupplot[title={IV, $16 \times 50$\\ $7.5 \to 12.5$}]
\addplot[rwthorange, mark=*] coordinates {(0,3) (0.5,12) (1,26) (2,44) (5,88)};
\addplot[rwthblue, mark=square*] coordinates {(0,3) (0.5,14) (1,39) (2,72) (5,169)};
\addplot[rwthlightblue, thick, mark=triangle*] coordinates {(0,3) (0.5,14) (1,44) (2,82) (5,197)};
\addplot[black, dashed, mark=none] coordinates {(0,3) (0.5,14) (1,46) (2,88) (5,218)};
\nextgroupplot[title={IV, $16 \times 50$\\ $17.5 \to 25$}]
\addplot[rwthorange, mark=*] coordinates {(0,3) (0.5,3) (1,7) (2,23) (5,79)};
\addplot[rwthblue, mark=square*] coordinates {(0,3) (0.5,3) (1,11) (2,30) (5,147)};
\addplot[rwthlightblue, thick, mark=triangle*] coordinates {(0,3) (0.5,3) (1,11) (2,34) (5,176)};
\addplot[black, dashed, mark=none] coordinates {(0,3) (0.5,3) (1,11) (2,34) (5,194)};
\nextgroupplot[title={VI, $16 \times 50$\\ $7.5 \to 12.5$}]
\addplot[rwthorange, mark=*] coordinates {(0,3) (0.5,19) (1,112) (2,338) (5,661)};
\addplot[rwthblue, mark=square*] coordinates {(0,3) (0.5,33) (1,237) (2,1484) (5,7660)};
\addplot[rwthlightblue, thick, mark=triangle*] coordinates {(0,3) (0.5,37) (1,288) (2,2104) (5,16533)};
\addplot[black, dashed, mark=none] coordinates {(0,3) (0.5,37) (1,328) (2,2795) (5,30158)};
\nextgroupplot[title={VI, $16 \times 50$\\ $17.5 \to 25$}]
\addplot[rwthorange, mark=*] coordinates {(1,13) (2,75) (5,384)};
\addplot[rwthblue, mark=square*] coordinates {(1,33) (2,201) (5,2486)};
\addplot[rwthlightblue, thick, mark=triangle*] coordinates {(0.5,7) (1,52) (2,311) (5,4676)};
\addplot[black, dashed, mark=none] coordinates {(0,3) (0.5,11) (1,71) (2,537) (5,10649)};
\nextgroupplot[title={VII, $16 \times 50$\\ $7.5 \to 12.5$}]
\addplot[rwthorange, mark=*] coordinates {(0,3) (0.5,24) (1,136) (2,399) (5,683)};
\addplot[rwthblue, mark=square*] coordinates {(0,3) (0.5,39) (1,317) (2,2235) (5,8840)};
\addplot[rwthlightblue, thick, mark=triangle*] coordinates {(0,3) (0.5,43) (1,374) (2,3313) (5,20772)};
\addplot[black, dashed, mark=none] coordinates {(0,3) (0.5,43) (1,414) (2,4341) (5,39660)};
\nextgroupplot[title={VII, $16 \times 50$\\ $17.5 \to 25$}]
\addplot[rwthorange, mark=*] coordinates {(0.5,11) (1,35) (2,110) (5,447)};
\addplot[rwthblue, mark=square*] coordinates {(0.5,18) (1,66) (2,301) (5,2823)};
\addplot[rwthlightblue, thick, mark=triangle*] coordinates {(0,3) (0.5,19) (1,89) (2,453) (5,5182)};
\addplot[black, dashed, mark=none] coordinates {(0,3) (0.5,22) (1,112) (2,764) (5,12251)};
\legend{$\Gamma = 1$, $\Gamma = 2$, $\Gamma = 3$, $\Gamma = \lvert I \rvert$}
\end{groupplot}
\end{tikzpicture}
\caption{Solutions in \ac{NOC}, summed over $t = 1, 2, 3$, for the instances with $\lvert I \rvert \times \lvert J \rvert$ facilities and customers. For $\Gamma = \lvert I \rvert$, these are all near-optimal solutions. A missing point means that \ac{NOC} is empty, i.e.\ $\alpha < \alpha^*$.}
\label{fig:fl_corridor}
\end{figure}
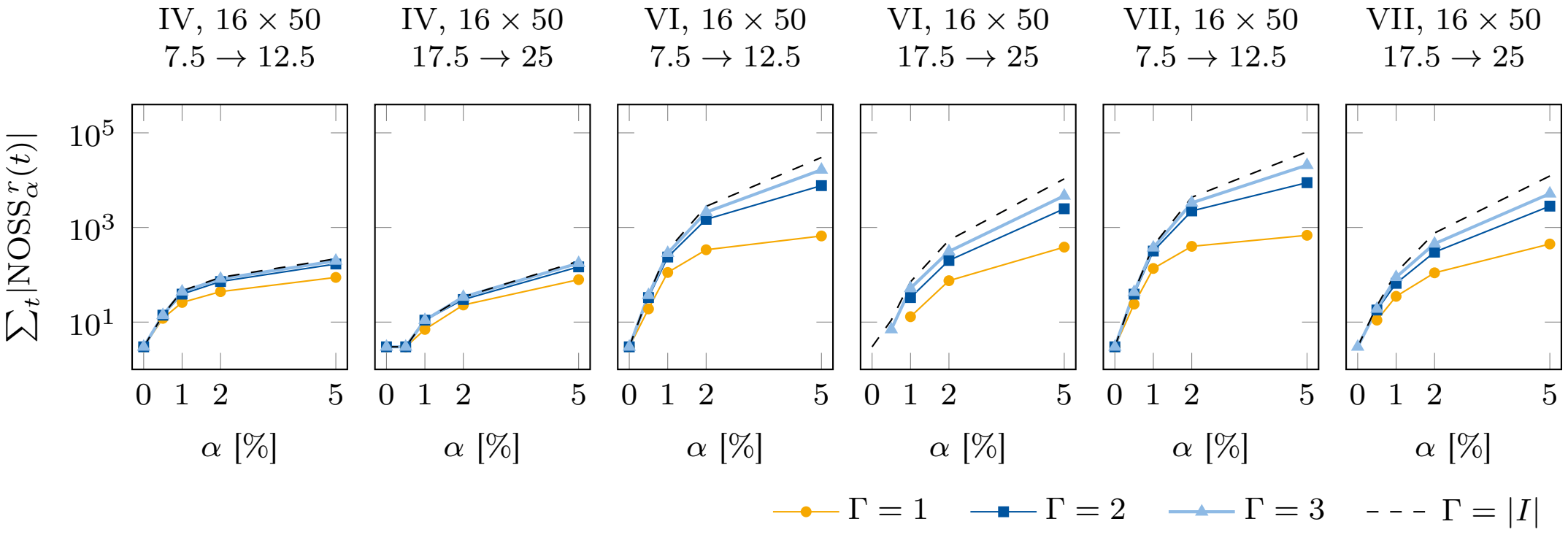

\Cref{fig:fl_corridor} shows the size of the corridor for $\lvert I \rvert = 16$, where we compute \ac{NOC} exactly.
For $\Gamma = \lvert I \rvert$, the number of near-optimal solutions over the three time periods grows from $3$ for $\alpha = 0$ to up to $39\,660$ for $\alpha = 5\,\%$.
Lock-in effects remove most of them: for $\Gamma = 1$ and $\alpha = 1\,\%$, between $18\,\%$ and $64\,\%$ of the near-optimal solutions are part of \ac{NOC}, and between $1.7\,\%$ and $41\,\%$ for $\alpha = 5\,\%$.
Hence, near-optimal solutions computed for each time period separately significantly overstate the options that remain on near-optimal pathways -- in a single time period, up to $99.9\,\%$ of the near-optimal solutions lie on no near-optimal pathway.
Given the costs of all opening vectors, computing \ac{NOC} with~\Cref{alg:compute_nossr} takes at most $7$\,seconds for up to $13\,763$ near-optimal solutions per time period. The costs require at most one transportation \ac{LP} per opening vector, since the cheapest assignment does not depend on $t$.

\Cref{tab:fl_alpha} summarises $\alpha^*$, $\Delta_{fair} := PoF_w - 1$ and $\Delta_{my} := \rho(x^{my}) - 1$.
In $25/54$ cases with $\Gamma \le 3$, no transformational pathway attains all period-wise optima, i.e. $\alpha^* > 0$. 
This happens if the period-wise optima change faster than $\Gamma$ allows, e.g. for fixed costs rising from $17.5$ to $25$ thousand, the number of open facilities drops from $8$ to $4$ in sets X and XIII, and $\alpha^* > 0$ even for $\Gamma = 3$.
In $6$ cases, $\Delta_{fair} > 0$, so that no perfect-foresight pathway lies in \ac{NOC} for $\alpha = \alpha^*$, and in $12$ cases the myopic pathway does not, e.g. $\Delta_{my} = 0.61\,\%$, whereas $\alpha^* = 0.29\,\%$ (set XIII, fixed costs rising from $7.5$ to $12.5$ thousand, $\Gamma = 1$).
All effects are small: $\alpha^* < 0.75\,\%$ and $\Delta_{fair} < 0.05\,\%$, so for $\alpha \ge 0.75\,\%$, a corridor exists in all instances, contains the myopic pathway, and its cheapest pathway costs at most $0.05\,\%$ more than a perfect-foresight pathway.
This is because all fixed costs grow at the same rate, so that $\Gamma$ is the only coupling between time periods.

\begin{table}[ht]
\centering
\caption{Number of instances with $\alpha^* > 0$, with $\Delta_{fair} > 0$ (no perfect-foresight pathway in \ac{NOC} for $\alpha = \alpha^*$) and with $\Delta_{my} > \alpha^*$ (myopic pathway outside \ac{NOC} for $\alpha = \alpha^*$), and largest values in \%, where $\Delta_{fair} := PoF_w - 1$ and $\Delta_{my} := \rho(x^{my}) - 1$, $\lvert J \rvert = 50$ customers and $w_t = 1$.}
\label{tab:fl_alpha}
\small
\begin{tabular}{rrrrrrrr}
\toprule
$\lvert I \rvert$ & $\Gamma$ & $\alpha^* > 0$ & $\max \alpha^*$ & $\Delta_{fair} > 0$ & $\max \Delta_{fair}$ & $\Delta_{my} > \alpha^*$ & $\max \Delta_{my}$ \\
\midrule
16 & 1 & 2/6 & 0.72 & 0/6 & 0.00 & 0/6 & 0.72 \\
 & 2 & 2/6 & 0.58 & 2/6 & 0.04 & 1/6 & 0.72 \\
 & 3 & 1/6 & 0.33 & 0/6 & 0.00 & 1/6 & 0.57 \\
\midrule
25 & 1 & 4/6 & 0.70 & 0/6 & 0.00 & 2/6 & 0.70 \\
 & 2 & 4/6 & 0.49 & 1/6 & 0.03 & 3/6 & 0.66 \\
 & 3 & 1/6 & 0.13 & 0/6 & 0.00 & 0/6 & 0.13 \\
\midrule
50 & 1 & 5/6 & 0.66 & 0/6 & 0.00 & 2/6 & 0.66 \\
 & 2 & 5/6 & 0.41 & 2/6 & 0.03 & 3/6 & 0.61 \\
 & 3 & 1/6 & 0.13 & 1/6 & $<0.01$ & 0/6 & 0.13 \\
\bottomrule
\end{tabular}
\end{table}

\section{An Application to Energy Systems}\label{sec:case_study}
To illustrate the approach, we use a long-term copper-plate capacity expansion model of Germany, France and Italy. We cover first a nominal and then a robust model.

\subsection{Mathematical Model and Data}
We consider two kinds of decisions: capacity investment in generation, storage and conversion, which happens on the scale of years, and operations, which happen at a scale of hours.
We model a time horizon of $25$ years, starting from a $2025$ brownfield $x_0$ with investments every five years.
We require that feasible transformational pathways start at the $2025$ brownfield, and reach a carbon-neutral end state. The 2025 stock retires linearly until 2050, and no new coal, gas or nuclear capacity may be built. To avoid misinvestment, newly installed capacity, i.e.~the capacity above the remaining $2025$ stock, must not decrease between time periods; we impose this on the features defined in the next paragraph.
What remains is to define $\mathcal{X}_t$, i.e. the set of feasible solutions for each individual time period.
For capacity investment, we require investment to be consistent with the brownfield remaining at this time. At the same time, investments have to respect physical limits for investment in each location, e.g. the maximum available space for installations.
For operations, we require that a feasible hourly dispatch exists for the weather year $1997$, the most expensive of the weather years $1980$--$2019$ for the $2050$ time period, in which the hours of three critical periods, $2$--$15$ December $2004$, $18$--$20$ January $2001$ and $19$--$22$ January $2015$, replace the same hours of $1997$, as in the synthetic time series of~\citet{Kebrich2026} (Supplementary Material, Section~S3).
The main features of the case study are summarised in~\Cref{tab:casestudy_basics}. The \ac{LP} of one time period is given in the Supplementary Material, Section~S1, and the techno-economic parameters and all data sources in Section~S2.

\begin{table}[ht]
\centering
\caption{Model elements of the energy system case study.}
\small
\begin{tabular}{@{}p{0.33\textwidth}p{0.64\textwidth}@{}}
\toprule
Time periods & $\{2025, 2030, \dots, 2050\}$; 2025 brownfield $x_0$ \\
Areas & Germany, France and Italy as one copper-plate node with country-specific capacity factors and potentials of variable renewable energy generators (Supplementary Material, Section S2) \\
Temporal resolution & Hourly, one weather year, capacity factors from \citet{DUNKEL2026_datasource}  \\
Technologies & Rooftop and open-field \ac{PV}, on- and offshore wind, coal and gas power plants, combined-cycle and
open-cycle H$_2$ turbines \citep{DanishEnergyAgency2026_Electricity}; nuclear power plants \citep{EuropeanCommission2021};
Li-ion batteries, salt caverns \citep{DanishEnergyAgency2026_Storage}; H$_2$ electrolysers \citep{DanishEnergyAgency2026_Fuels} \\ \\
Demand & Electricity, NZ-2050 scenario \citep{Kluetz2026} \\
Brownfield 2025 & Energy-Charts~\citep{FraunhoferISE2026};
Italian PV and batteries: Terna, 31 Dec 2025~\citep{Terna2026,ItaliaSolare2026} \\
\midrule Intertemporal feasibility ($\Theta_t$) & No decrease in newly built capacity per feature \\
\bottomrule
\end{tabular}
\label{tab:casestudy_basics}
\end{table}

The cost $C_t(x_t)$ is the \ac{TAC} of the capacity installed in time period $t$, i.e. annualised investment, fixed operation and maintenance costs, and operating costs in this weather year at the prices of time period $t$, including stock. Operating costs comprise fuel and variable operation and maintenance costs. Since decarbonisation is enforced by the phase-out of the coal, gas and nuclear stock, we do not include a CO$_2$ price; until the remaining coal and gas stock retires, it is thus dispatched at fuel and variable costs only, which favours it in early time periods.

\paragraph{Representative sets.}
We describe solutions by \emph{features} $\varphi_t(x) \in \mathbb{R}^{\lvert F \rvert}$, here specifically \ac{PV} (open-field + rooftop, in GW), Wind (onshore + offshore, in GW), Battery (Li-ion energy, in GWh), H$_2$ system (electrolysers + H$_2$ combined cycle + H$_2$ open cycle, in GW; salt caverns excluded due to unit scales). For each time period $t$, we compute a finite set $\mathcal{D}_t$ of feasible designs: for each $\alpha$, we start with the $2\lvert F \rvert$ designs that minimise or maximise one feature subject to $C_t(x) \le (1+\alpha)\,OPT(t)$. We then extend this with the method of \citet{Turan2026}, which also provides an upper bound $\gamma_t$ on the distance of every point of the projected near-optimal space to the convex hull of the features of the near-optimal designs in $\mathcal{D}_t$, relative to the range of each feature. Since the feasible set of an \ac{LP} is convex and its objective is linear, every convex combination of designs in $\mathcal{D}_t$ is feasible, and the cheapest such combination with features $z$ costs
$$ \hat C_t(z) \coloneqq \min\Big\{\sum_{d \in \mathcal{D}_t} \lambda_d\, C_t(d) : \sum_{d \in \mathcal{D}_t} \lambda_d \, \varphi_t(d) = z,~\sum_{d \in \mathcal{D}_t} \lambda_d = 1,~\lambda \ge 0\Big\}, $$ an upper bound on $\min\{C_t(x) : x \in \mathcal{X}_t,~\varphi_t(x) = z\}$.
We choose $S_t$ as the features of the designs $d \in \mathcal{D}_t$ with $C_t(d) \le (1+\alpha)\,OPT(t)$, and the points $z$ of a grid, between the smallest and largest feature values of the designs in $\mathcal{D}_t$ with $C_t(d) \le (1+\alpha)\,OPT(t)$, for which $\hat C_t(z) \le (1+\alpha)\,OPT(t)$. For each $\alpha$, the grid is the same for all time periods in the capacity built beyond the remaining 2025 stock, including $0$. 
Per feature, its spacing is the mean over the time periods of the range of these designs divided by~$9$. Thus, $S_t$ lies in the projection of $\ac{NOSS}(t)$, and instead of one \ac{LP} per grid point we solve $113$ to $239$ \acp{LP} per time period and $\alpha$, and one small \ac{LP} in $\lvert \mathcal{D}_t \rvert \le 891$ variables per grid point. 
Between consecutive time periods, we use
$$ \Theta_t(x,x') = 1 \;\Leftrightarrow\; \varphi_{t+1}(x') - \varphi^0_{t+1} \ge \varphi_t(x) - \varphi^0_t, $$
where $\varphi^0_t$ are the features of the 2025 stock remaining in time period $t$, and $\ge$ holds component-wise; thus, $\Theta_t$ depends on $x_t$ only through $\varphi_t(x_t)$. 
We use the cover notion of \Cref{sec:rep_noss}, for which we discretise the feature space along a grid.
Since grid points outside the convex hull of the near-optimal designs in $\mathcal{D}_t$ are not in $S_t$, $S_t$ is in general a $\delta$-cover, for the half grid spacing $\delta$, only of the points $z$ whose $(\delta + \gamma_t)$-neighbourhood lies in the projection of $\ac{NOSS}(t)$: the grid point $s$ closest to such a $z$ has a $\gamma_t$-neighbourhood in the projection, hence lies in the convex hull, i.e.~$\hat C_t(s) \le (1+\alpha)\,OPT(t)$. 
Since the grid is the same in every time period, rounding to the closest grid point keeps the order of every feature, so the closest grid points of a pathway that satisfies $\Theta$ satisfy $\Theta$ as well. Hence, the proof of~\Cref{thm:apx_quality} holds with $\varepsilon = 0$, and (1) to (3) hold with $\Theta$ itself for the near-optimal pathways through such points.
This is a simplified variant of Modelling All Alternatives~\citep{Pedersen2021}, which computes all vertices of the projected near-optimal space.
For this example, $S_t$ contains $158$ to $2\,816$ points, $150$ to $888$ of them designs, for $\alpha = 1\,\%$ to $10\,\%$. We stop the method of \citet{Turan2026} once $\gamma_t \le 5\,\%$, which takes $52$ to $115$ iterations.

\subsection{Results}
We compare the \ac{NOC} with the myopic and the perfect-foresight \ac{MGA}. The myopic \ac{MGA} minimises and maximises every feature in time period $t$ over the successors of $x^{my}_{t-1}$ with $C_t(x) \le (1+\alpha)\,C_t(x^{my}_t)$. 
In contrast, \citet{VanGreevenbroek2025_Hydrogen} start each horizon from the extreme design of the previous one.
The perfect-foresight \ac{MGA} minimises and maximises every feature in every time period over all transformational pathways with $\sum_{t \in \T} C_t(x_t) \le (1+\alpha)\,OPT_w$.
The myopic pathway, the perfect-foresight pathway and the sequence of period-wise optima coincide. This is because the period-wise optima grow in every feature, e.g. \ac{PV} from $344$ to $1\,037$\,GW and batteries from $526$ to $1\,535$\,GWh between 2030 and 2050, so that their sequence satisfies $\Theta$, cf.~\Cref{lem:alpha_star} for $\alpha = 0$. Accordingly,~\Cref{alg:compute_nossr} removes no point of $S_t$ for $\alpha \le 5\,\%$, and at most $0.1\,\%$ for $\alpha = 10\,\%$. Unlike in~\Cref{sec:facility_location_example}, every near-optimal design of a time period thus lies on a near-optimal pathway.
Imposing $\Theta$ per technology, or per technology and country, instead of per feature leaves the range of every feature unchanged for all $\alpha$ and time periods, and leaves $\alpha^*$ at $0$ (Supplementary Material, Section~S6).
On average, an \ac{LP} of the perfect-foresight \ac{MGA} takes $68$\,s of solver time with $16$ threads, and an \ac{LP} of one time period $10$\,s with $3$ threads. 
On similar specifications, computing the $3\,962$ LPs of the near-optimal designs in the perfect-foresight model would take about $75$\,h, $30$ times as long as for the corridor, whose time periods run in parallel: in Gurobi work units, which do not depend on the machine load and barely on the number of threads, the perfect-foresight optimum takes $133.0$ work units, $5.2$ times the $25.7$ of the optima of all time periods together (Supplementary Material, Table~S13), and one \ac{LP} with $16$ threads uses the available compute less efficiently than five \acp{LP} with $3$ threads each.

\begin{figure}[h!]
    \centering
    \includegraphics[width=0.95\linewidth]{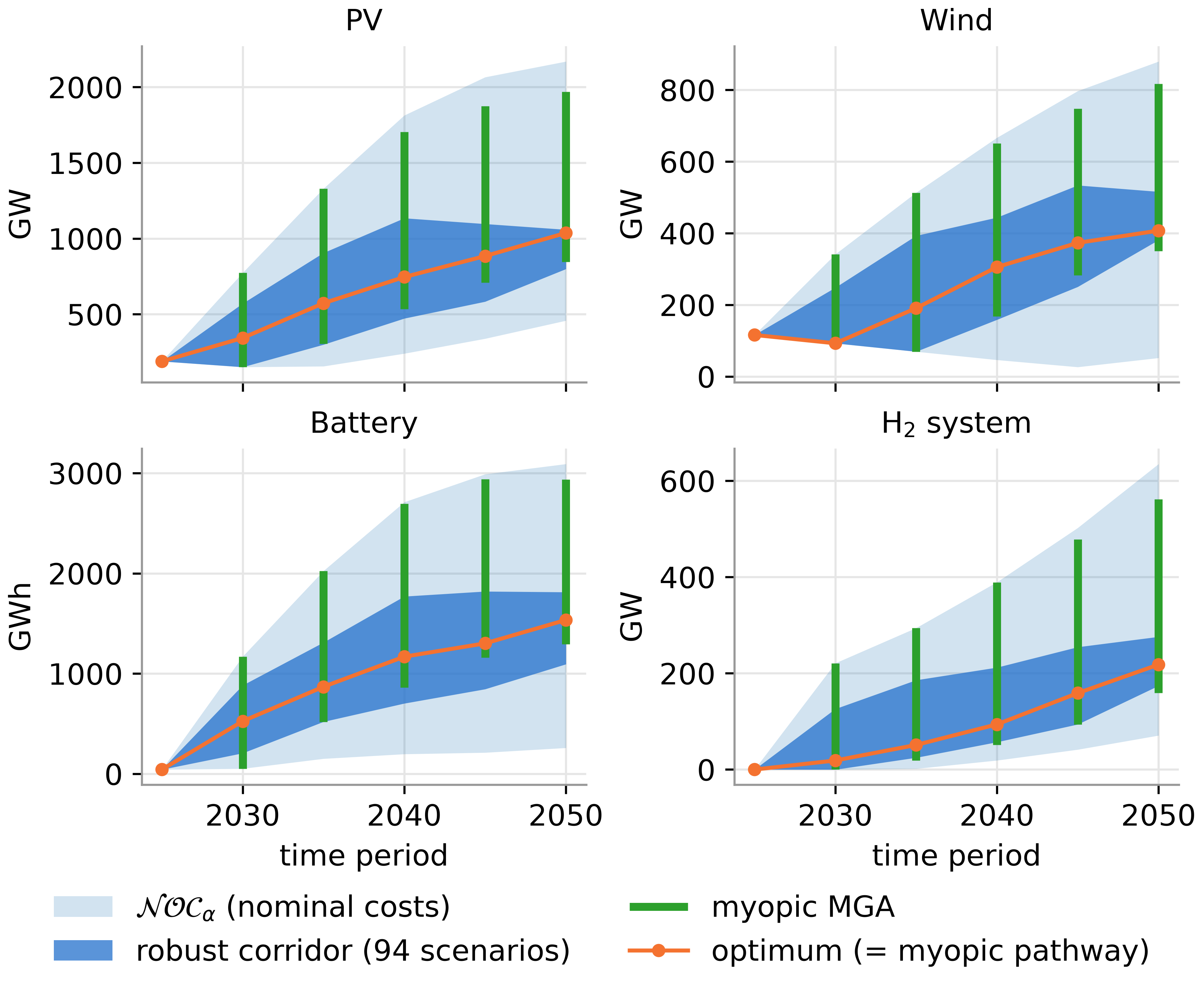}
    \caption{Feature ranges of the nominal \ac{NOC}, the robust corridor ($k = 94$) and the myopic \ac{MGA} for $\alpha = 10\,\%$, and the optimum, which is also the myopic and the perfect-foresight pathway.}
    \label{fig:something_happens}
\end{figure}

We find that the myopic \ac{MGA} ranges are smaller, and the perfect-foresight \ac{MGA} ranges are broader than the \ac{NOC}.
The former is due to lock-in: in the myopic \ac{MGA}, every feature is bounded from below via $\Theta$ by the myopic design of the previous time period, whereas the \ac{NOC} keeps designs with different lower bounds for later time periods. Hence, the myopic ranges are narrower from 2035 on (\Cref{fig:something_happens}); for $\alpha = 5\,\%$ in 2050, the myopic \ac{MGA} spans $847$ to $1\,661$\,GW of \ac{PV} and $1\,293$ to $2\,456$\,GWh of batteries, the \ac{NOC} $598$ to $1\,759$\,GW and $579$ to $2\,556$\,GWh (Supplementary Material, Section~S6).
In comparison, the perfect-foresight \ac{MGA} allows shifting costs and the corresponding capacities between time periods: for $\alpha \in \{1, 2, 5, 10\}\,\%$, the time period of the minimised or maximised feature can absorb the slack, with $\max_{t \in \T} C_t(x_t)/OPT(t)$ up to $1.06$, $1.11$, $1.22$ and $1.44$, respectively.
All computations were done on an Intel Core Ultra 7 255H CPU with $16$ cores and $32$\,GB RAM, using Gurobi $13.0.3$ with up to $3$ threads per process (all $16$ cores for the perfect-foresight \ac{MGA}).

\paragraph{Robustness against cost scenarios.}
So far, we assumed future costs $C_t(x)$ to be fixed in advance. 
Clearly, this is unrealistic, as long-term projections of the costs of infrastructure tend to be unreliable~\citep{Way2022}.
Thus, one demand on models for long-term planning is the ability to deal with uncertainty, which we assume to be given as cost scenarios $\mathcal{C}^1, ...,\,\mathcal{C}^k$, where costs may deviate in some or all time periods.
To illustrate the proposed approach, we derive $k = 94$ scenarios shown in the Supplementary Material, Section~S4: each of the ten buildable technologies and the fuels (coal and gas together) at their low and high value ($22$), the groups \ac{PV}, wind, batteries and hydrogen at their low and high value ($8$), all pairs of these groups and the fuels in all four combinations ($40$), all investment costs low or high, renewables low with batteries and hydrogen high, and vice versa ($4$), and $20$ random corners ($20$).

We require robustness in the sense of bounded regret for cost scenarios per time period. For nominal costs $\mathcal{C}^0$ and period-wise costs $C_t(x; \mathcal{C})$, we replace $\ac{NOSS}(t)$ by 
$$ \ac{NOSS}^{\mathrm{rob}}(t) \coloneqq \{y \in \mathcal{X}_t : C_t(y; \mathcal{C}^s) \le (1+\alpha)\, OPT(t; \mathcal{C}^s) \text{ for } s = 0, \dots, k\},$$
where the optima are given by $OPT(t; \mathcal{C}) \coloneqq \min_{x \in \mathcal{X}_t} C_t(x; \mathcal{C})$.
Thus, $\ac{NOSS}^{\mathrm{rob}}(t)$ is the intersection of the near-optimal spaces of all cost scenarios, which \citet{Grochowicz2023} intersect across weather years for a single investment period.
\citet{Neumann2023} explore the near-optimal spaces of a fully renewable European power system under technology cost uncertainty.
Note that \citet{VanGreevenbroek2025_Hydrogen} call the intersection of the projected near-optimal ranges of all scenarios at each horizon a \enquote{robust corridor}. 
Our understanding of robustness is more restrictive; we  intersect the near-optimal spaces before projecting them and require robust near-optimal predecessors and successors.
The robust slack $\alpha^{\mathrm{rob}}_t(z)$ of a point $z$ is the smallest $\alpha$ for which $z$ lies in the projection of $\ac{NOSS}^{\mathrm{rob}}(t)$:
$$ \alpha^{\mathrm{rob}}_t(z) \coloneqq \min\Big\{\alpha : y \in \mathcal{X}_t,~\varphi_t(y) = z,~C_t(y; \mathcal{C}^s) \le (1+\alpha)\, OPT(t; \mathcal{C}^s) \text{ for } s = 0, \dots, k\Big\}.$$
For a design $x$, we report its own robust slack $\max_{s = 0, \dots, k} C_t(x; \mathcal {C}^s)/OPT(t; \mathcal{C}^s) - 1$; for a pathway, we take the largest value over its time periods.
Applying~\Cref{alg:compute_nossr} to the potential energy system designs $z \in S_t$ with $\alpha^{\mathrm{rob}}_t(z) \le \alpha$ yields the robust corridor, and the bottleneck recursion of~\Cref{sec:rep_noss} with $\rho(t,z) \coloneqq 1 + \alpha^{\mathrm{rob}}_t(z)$ yields the smallest $\alpha$ for which it exists, $\alpha^*_{\mathrm{rob}}$. Since $\alpha^{\mathrm{rob}}_t$ is convex in $z$, we solve an \ac{LP} only where bounds from already solved \acp{LP} do not decide $\alpha^{\mathrm{rob}}_t(z) \le \alpha$ on the grid of $S_t$ (Supplementary Material, Section~S5). On the grids of all values of $\alpha$, this takes $7.0$\,h of solver time (Supplementary Material, Section~S7), the scenario optima $0.94$\,h, and the most robust designs $0.10$\,h. Since a design consists of its capacities only (\Cref{sec:exact_noss}), each \ac{LP} contains one copy of the dispatch per fuel-price level. We add the features of the design minimising  $\alpha^{\mathrm{rob}}_t$ to $S_t$ for every $t$, without counting them in $\lvert S_t \rvert$; these designs satisfy $\Theta$ and exceed $OPT(t)$ by at most $0.15\,\%$, so that $\alpha^*_{\mathrm{rob}}$ attains its lower bound $\max_{t \in \T} \min_z \alpha^{\mathrm{rob}}_t(z)$ for all $\alpha \in \{1, 2, 5, 10\}\,\%$.

\Cref{tab:robust} shows the robust slack of the nominal optimum, i.e. the maximal additional costs that may be incurred for a scenario compared to what would have been optimal investment if costs of that scenario had been known in advance.
The slack grows from $1.78\,\%$ in 2030 to $9.52\,\%$ in 2050, since the investment scenarios only affect new capacity, whose share grows as the 2025 stock retires. 
In practice, this means relying on single, fixed solutions leads to increasing misinvestment over time.
In $2050$, no feasible design has a robust slack below $8.38\,\%$. Hence, the robust corridor is empty for $\alpha \le 5\,\%$, and $\alpha^*_{\mathrm{rob}} = 8.38\,\%$, attained in 2050. A pathway attaining it lies in the \ac{NOC} already for $\alpha = 1\,\%$; it is more robust than the nominal optimum ($9.52\,\%$) and than the $40$ pathways of the perfect-foresight \ac{MGA} (at least $9.11\,\%$ for $\alpha = 1\,\%$, and $21.51\,\%$ for $\alpha = 10\,\%$). For $\alpha = 10\,\%$, the robust corridor keeps $36$ of $2\,816$ points in $2050$ and $0.34\,\%$ of the pathways. 
\Cref{fig:something_happens} shows that robustness removes most of the freedom of the \ac{NOC}, above all towards 2050: in 2050, \ac{PV} ranges from $799$ to $1\,059$\,GW instead of $458$ to $2\,169$\,GW. The robust corridor is still not a single pathway, but designs with very much or very little of one feature are not in it. From 2040 on, the myopic \ac{MGA} misses the lower end of the robust corridor in \ac{PV} and batteries, e.g.\ $799$ to $847$\,GW of \ac{PV} and $1\,094$ to $1\,293$\,GWh of batteries in 2050, since lock-in bounds it from below. The worst cases are random corners, i.e.\ simultaneous deviations of many technologies. If the costs within a technology group deviate jointly ($84$ scenarios, see the Supplementary Material, Section~S4), the smallest robust slack in $2050$ drops from $8.38\,\%$ to $5.29\,\%$; the perfect-foresight \ac{MGA} attains at best $6.50$\,\%, the nominal optimum $6.79$\,\%.
\begin{table}[ht]
\centering
\caption{Robust slack $\alpha^{\mathrm{rob}}_t$ and corridor size under different cost scenarios ($k=94$)}
\label{tab:robust}
\small
\begin{tabular}{@{}lrrrrr@{}}
\toprule
& 2030 & 2035 & 2040 & 2045 & 2050 \\
\midrule
$\alpha^{\mathrm{rob}}_t$ of the nominal optimum [\%] & $1.78$ & $2.95$ & $5.06$ & $6.31$ & $9.52$ \\
$\alpha^{\mathrm{rob}}_t$ on the pathway attaining $\alpha^*_{\mathrm{rob}}$ [\%] & $1.11$ & $2.50$ & $4.26$ & $6.12$ & $8.38$ \\
\midrule
$|S_t|$ for $\alpha = 10\,\%$ & $587$ & $1\,037$ & $1\,738$ & $2\,420$ & $2\,816$ \\
of these in the robust corridor & $453$ & $572$ & $554$ & $295$ & $36$ \\
\bottomrule
\end{tabular}
\end{table}

\section{Conclusion}
In this work, we proposed \aclp{NOC} for long-term \aclp{SDP}: for every time period, they contain the partial solutions of all pathways whose cost is near-optimal in every time period.
We showed that corridors are the largest families of near-optimal sets with feasible predecessors and successors, and computed representative corridors from finite samples with $\mathcal{O}(S_{\max}^2\lvert \T \rvert)$ evaluations of the reachability maps, with
approximation guarantees for $\delta$-covers. 
A corridor exists if and only if $\alpha \ge \alpha^*$, where $\alpha^*$ bounds the price of intertemporal fairness. 
Unlike perfect-foresight and myopic pathways, corridors bound the cost of every time period, contain no dead ends, and allow evaluating decisions without further optimisation.

In a sequential facility location problem, lock-in effects removed up to $99.9\,\%$ of the near-optimal solutions of a time period, while $\alpha^*$ stayed below $0.75\,\%$ and the price of intertemporal fairness below $1.0005$. Here, $\alpha^*$ quantifies the value of flexibility. In a capacity expansion model of Germany, France and Italy, lock-in effects remove few designs, but pathways of the perfect-foresight \ac{MGA} shift costs between time periods, up to $44\,\%$ above a period's optimum for $\alpha = 10\,\%$, which the \ac{NOC} excludes by construction. Choosing within the \ac{NOC} for $\alpha= 1\,\%$ by robustness against the cost scenarios yields a pathway with the smallest achievable robust slack, $8.38\,\%$ in 2050, whereas the nominal optimum needs $9.52\,\%$.

Our case study requires operability in one weather year with three inserted critical periods; since operability across many weather years can change near-optimal designs~\citep{Ruhnau2022}, requiring it for several weather years, i.e.\ a stricter $\mathcal{X}_t$, is a natural next step. 
Computationally, the bottleneck is sampling the near-optimal sets, whose projections may have exponentially many vertices in the number of features, i.e.\ of technologies and regions. Under cost uncertainty, one $\alpha$ for all time periods is strict, since the robust slack of the nominal optimum grows with the share of new capacity; period-dependent thresholds $\alpha_t$ leave~\Cref{alg:compute_nossr} unchanged. 
Additionally, if the cost scenario is known before the first decision, re-planning can outperform every pathway of the \ac{NOC}, which contains only designs that are near-optimal under nominal costs. However, existing corridors can easily be evaluated under different conditions; combining corridors with adaptive pathways~\citep{Haasnoot2013} is a promising direction.

Finally, decomposition into near-optimal spaces can also be applied to other axes on which fairness is desired. Consider different nations participating in one energy system. \citet{VanGreevenbroek2025_Flexibility} show that individual regions retain extensive near-optimal design flexibility within a near-optimal European system, provided they coordinate. Requiring that an overall international optimum deviates not too much from nationally optimal decisions is a natural requirement. Assembling overall system designs from nationally near-optimal decisions might be a practically interesting strategy, although we lose the acyclic order of the time periods, which enables efficient evaluation of the corridors.

\section*{Declaration of competing interest}
The authors declare that they have no known competing financial interests or personal relationships that could have appeared to influence the work reported in this paper.

\section*{Funding}
Felix Engelhardt was supported by the Deutsche Forschungsgemeinschaft (DFG, German Research Foundation) – 2236/2.
This work was supported by the Helmholtz Association as part of the Platform for the Design of a Robust Energy System and Raw Material Supply (RESUR) and the program \enquote{Energy System Design}.
This research, as part of RESUR~II (grant number 03EI1123B), was supported within the scope of energy research by the Federal Ministry for Economic Affairs and Energy on the basis of a decision by the German Bundestag.
This work was partly funded by the European Union (ERC, MATERIALIZE, 101076649). Views and opinions expressed are however those of the authors only and do not necessarily reflect those of the European Union or the European Research Council Executive Agency. Neither the European Union nor the granting authority can be held responsible for them.

\section*{CRediT authorship contribution statement}

\textbf{Felix Engelhardt:} Conceptualization, Methodology, Formal analysis, Software, Validation, Investigation, Writing -- original draft, Visualization, Project administration, Data curation. \textbf{Sebastian Kebrich:} Conceptualization, Methodology, Formal analysis, Software, Validation, Investigation, Writing -- original draft, Visualization, Project administration, Data curation. \textbf{Christina Büsing:} Supervision, Funding acquisition. \textbf{Heidi Heinrichs:} Resources, Writing -- review \& editing, Supervision, Funding acquisition.  

\section*{Declaration of generative AI in the writing process}
The authors used Claude Opus 5.5 and 5.6 to review and generate code and to propose and revise text. Afterwards, the authors reviewed and edited the content as needed and take full responsibility for the content of the publication.

\section*{Data availability}
Code and data are available at \href{https://github.com/FZJ-IEK3-VSA/Transformational-Corridors-for-Sequential-Decision-Problems}{TCSDP}.

\bibliography{bibliography.bib}
\end{document}